\documentclass[10pt,a4paper]{article}
\usepackage[utf8]{inputenc}
\usepackage{amsmath,amssymb,amsthm,mathtools,bm}
\usepackage{booktabs,longtable,tabularx,array,adjustbox}
\usepackage{xcolor}
\usepackage{algorithm,algpseudocode}
\usepackage{enumitem,float,graphicx}
\usepackage{xurl}
\usepackage[a4paper,margin=25mm]{geometry}
\usepackage[authoryear,round]{natbib}
\usepackage{authblk}
\usepackage{hyperref}
\hypersetup{colorlinks=true,linkcolor=black,citecolor=black,urlcolor=blue}
\setcitestyle{aysep={,},citesep={;},round}
\definecolor{revisionblue}{RGB}{0,69,170}
\newif\ifshowchanges
\showchangesfalse
\newcommand{\rev}[1]{\ifshowchanges{\color{revisionblue}#1}\else#1\fi}
\newenvironment{revised}{\ifshowchanges\color{revisionblue}\fi}{}
\definecolor{revisiongreen}{RGB}{0,120,60}
\newif\ifshowchangesb
\showchangesbfalse
\newcommand{\revb}[1]{\ifshowchangesb{\color{revisiongreen}#1}\else#1\fi}
\newenvironment{revisedb}{\ifshowchangesb\color{revisiongreen}\fi}{}
\newtheorem{theorem}{Theorem}[section]
\newtheorem{proposition}[theorem]{Proposition}
\newtheorem{corollary}[theorem]{Corollary}

\theoremstyle{plain}
\newtheorem{definition}[theorem]{Definition}
\newtheorem{example}[theorem]{Example}
\newtheorem{remark}[theorem]{Remark}
\newcommand{\tn}[1]{\widetilde{#1}}

\newcommand{\R}{\mathbb{R}}
\newcommand{\pos}[1]{\left(#1\right)_+}
\newcommand{\D}{\Delta}
\newcommand{\widmax}{\mathop{\widetilde{\max}}}

\begin{document}
\title{Variable neighborhood search and tabu search algorithms for solving hesitant fuzzy number linear programming problems using modified Kerre's method}
\author[1]{Mohammad Hasan Safareh}
\author[2]{Khatere Ghorbani-Moghadam\thanks{Corresponding author: \href{mailto:k.ghorbani@khu.ac.ir}{k.ghorbani@khu.ac.ir}}}
\affil[1]{Undergraduate Student, Faculty of Mathematical Sciences, Kharazmi University, Tehran, Iran.}
\affil[2]{Mosaheb Institute of Mathematics, Kharazmi University, Tehran, Iran.}
\date{}
\maketitle
\begin{abstract}
We extend modified Kerre's method to triangular hesitant fuzzy numbers with consistently ordered components of fixed characteristic, obtaining an explicit $O(p)$ formula. We establish a local connection with linear ranking under positive-width assumptions, demonstrate non-transitivity and possible nonexistence of Kerre-optimal solutions, and distinguish exact from heuristic optimality checks. Variable neighborhood search (VNS) and tabu search (TS) heuristics use four structured subproblems; successive linearization does not globally solve convex maximization. On 13 random instances with up to 5000 variables, TS-HK returns the unique ranking minimizer, with no defeating point found. A finite degeneracy check identifies 51 instances without Kerre-optimal solutions. Relative to ranking-based solutions, TS-HK achieves approximately 90\% median instance-wise reduction in defeat margins for 20 small instances (exact margins) and 31 larger instances (sampled lower bounds). TS-HK outperforms VNS-HK on 18 small and 12 larger instances under the reported tie thresholds.

\end{abstract}

\section{Introduction}\label{sec:intro}
In many real-world linear programs, the parameters are supplied by experts who are not aware of their precise values. Fuzzy number linear programming (FNLP) models such situations by fuzzy coefficients \citep{maleki,mahdavi2006,ganesan}. \rev{A systematic review by Ghanbari et al. \citeyearpar{ghorbanireview2020} distinguishes formulations involving fuzzy variables, fuzzy objective or constraint parameters, and fully fuzzy models, and documents the respective roles of ranking-based reformulations and direct solution strategies.} In practice, several experts may hesitate among several possible membership functions for the same coefficient. Hesitant fuzzy sets, introduced by Torra \citeyearpar{torra}, and hesitant fuzzy numbers (HFNs) \citep{ranjbar2020,ranjbar2022} are designed for such settings. We consider
\begin{equation}\label{eq:problem}
\min_{x\in X}\ \tn f(x)=\tn c^{\,T}x,\qquad X=\{x\in\R^n:Ax\le b,\ x\ge0\},
\end{equation}
where $A\in\R^{m\times n}$ and $b\in\R^m$ are crisp, and every $\tn c_j$ is a triangular HFN. Because the pairwise Kerre relation may not be transitive, the notation ``$\min$'' is interpreted through the undefeated-point criterion defined in Section~\ref{sec:properties}, rather than as minimization under a total order.

Several methods address HFLP models. Ranjbar et al. \citeyearpar{ranjbar2020,ranjbar2022} developed HFN arithmetic and comparison methods; Saghi et al. \citeyearpar{saghi2023} introduced a simplex algorithm with hesitant costs. Recent surveys \citep{xu2026} place these contributions in a broader set of hesitant fuzzy programming models. A separate complete-ranking approach for trapezoidal hesitant fuzzy information has also been investigated \citep{ranking2025}. Ranking-based approaches formulate crisp optimization models; their comparison semantics need not coincide with the Kerre relation used here.

For FNLP, Ghanbari et al. \citeyearpar{ghanbari2019} proposed modified Kerre's method, avoiding direct construction of the fuzzy maximum, with a VNS-based solution procedure. Related developments include fuzzy quadratic programming \citep{ghanbariquad}, particle swarm methods \citep{ghanbaripso} and bipolar fuzzy numbers \citep{ghanbaribipolar}.

\rev{Subsequent studies have applied modified Kerre's method to fuzzy multi-criteria project portfolio selection \citep{sohrabi2024portfolio} and fuzzy fractional programming \citep{alsaad2024fractional}, where VNS-based procedures compare fuzzy outcomes directly rather than relying exclusively on a scalar ranking. The same comparison-oriented strategy was further considered in a fuzzy bus-terminal location model with adapted neighborhood structures \citep{rahdar2025terminal}. For a different uncertainty representation, Ibrahim-Alsaad et al. \citep{alsaad2025bipolarfractional} developed VNS for bipolar fuzzy fractional programming. These applications motivate a systematic treatment of the matching and comparison of multiple plausible membership functions, as required by HFNs; they do not themselves establish a hesitant-fuzzy comparison rule.}

\rev{Other solution paradigms, such as the ABS--GA hybrid for fuzzy optimization with LR fuzzy coefficients \citep{mehrabian2026absga}, provide a complementary algorithmic context but use a different problem setting from the present HFN comparison model.} We study the triangular HFN extension of modified Kerre's method and its implications for direct search.

\begin{revised}
Our contributions are: (i) an explicit, componentwise triangular HFN comparison together with a deterministic matching convention; (ii) conditional ranking-based optimality results, non-transitivity, and a rigorously demonstrated nonexistence example; (iii) VNS and TS search rules and transparent limitations of their LP-based local search; and (iv) numerical comparisons using defeat margins, with explicit distinction between exact values and lower bounds\revb{, and a verified classification of the instances that have no Kerre-optimal solution}. In particular, we do \emph{not} assert that the unique ranking minimizer is the only possible Kerre optimum unless the required nondegeneracy condition is established.
\end{revised}

The remainder of the paper is organized as follows. Section~\ref{sec:prelim} reviews the necessary preliminaries. Section~\ref{sec:comparison} extends modified Kerre's method to triangular hesitant fuzzy numbers. Section~\ref{sec:properties} examines the properties of the comparison relation and establishes results on optimality and nonexistence of Kerre-optimal solutions. Section~\ref{sec:alg} presents the proposed variable neighborhood search (VNS-HK) and tabu search (TS-HK) algorithms. Section~\ref{sec:experiments} reports and discusses the numerical experiments. Finally, Section~\ref{sec:conclusion} summarizes the main findings and outlines directions for future research. Appendix~\ref{app:checks} provides validation checks for the numerical data.

\section{Preliminaries}\label{sec:prelim}
In this section, we recall the definitions and basic operations of fuzzy numbers needed in the subsequent analysis. We then review Kerre's method and modified Kerre's method for triangular fuzzy numbers. Finally, we introduce the hesitant fuzzy representation and specify the component-matching convention used throughout this paper.

\subsection{Fuzzy numbers and basic operations}

\begin{definition}\label{def:fuzzy-set}
\citep{dubois} A fuzzy set $\tn M$ on $\R$ is characterized by a membership function $\mu_{\tn M}:\R\to[0,1]$, where $\mu_{\tn M}(z)$ denotes the degree of membership of $z$ in $\tn M$. For $0<\alpha\leq 1$, its $\alpha$-cut is defined by
\begin{equation*}
[\tn M]_\alpha=\{z\in\R:\mu_{\tn M}(z)\geq\alpha\}.
\end{equation*}
We take the $0$-cut to be the closure of $\{z\in\R:\mu_{\tn M}(z)>0\}$.
\end{definition}

\begin{definition}\label{def:fuzzy-number}
\citep{dubois} A fuzzy number is a normal, upper semicontinuous, fuzzy convex set on $\R$ with compact support. Thus its membership function attains the value $1$, and each $\alpha$-cut, for $0<\alpha\leq 1$, is a nonempty compact interval.
\end{definition}

\begin{definition}\label{def:tfn}
\citep{dubois} A triangular fuzzy number (TFN) is denoted by $\tn M=(a/b/c)$, where $a\leq b\leq c$. The parameters $a$ and $c$ are the endpoints of its support, and $b$ is its mode. For $a<b<c$, its membership function is given by
\begin{equation}\label{eq:tfn-membership}
\mu_{\tn M}(z)=
\begin{cases}
(z-a)/(b-a), & a\leq z<b,\\
1, & z=b,\\
(c-z)/(c-b), & b<z\leq c,\\
0, & \text{otherwise}.
\end{cases}
\end{equation}
When $a=b$ or $b=c$, the corresponding arm is omitted and the membership at the mode remains $1$. In particular, a real number $b$ is represented by the degenerate TFN $(b/b/b)$.
\end{definition}

For a TFN $\tn M=(a/b/c)$, the left and right spreads are $b-a$ and $c-b$, respectively. Its $\alpha$-cuts can be expressed as
\begin{equation}\label{eq:tfn-alpha}
[\tn M]_\alpha=[a+\alpha(b-a),\ c-\alpha(c-b)],\qquad 0\leq\alpha\leq 1.
\end{equation}
In particular, the $1$-cut is the singleton $\{b\}$.

\begin{proposition}[Arithmetic of TFNs \citep{dubois}]\label{prop:tfn-arithmetic}
Let $\tn M=(a/b/c)$ and $\tn N=(a'/b'/c')$ be TFNs, and let $\lambda\geq 0$. Then
\begin{align*}
\lambda\tn M&=(\lambda a/\lambda b/\lambda c),\\
\tn M\oplus\tn N&=(a+a'/b+b'/c+c').
\end{align*}
\end{proposition}
These operations are sufficient for the objective function of \eqref{eq:problem}, since the decision variables are nonnegative and crisp.

\subsection{Kerre's method for comparing fuzzy numbers}

In contrast to a scalar ranking function, Kerre's method compares two fuzzy numbers using their distances from their fuzzy maximum. For a broader discussion of the properties of fuzzy-quantity ordering approaches, see \citet{wang1,wang2}. We first recall the two notions involved in this comparison. For brevity, we write $\tn M(z)$ for $\mu_{\tn M}(z)$.

\begin{definition}\label{def:fuzzy-maximum}
\citep{ghanbari2019} Under the extension principle, the fuzzy maximum of two fuzzy numbers $\tn M$ and $\tn N$ has membership function
\begin{equation}\label{eq:fuzzy-maximum}
\widmax(\tn M,\tn N)(z)
=\sup\{\min(\tn M(u),\tn N(v)):u,v\in\R,\ \max(u,v)=z\}.
\end{equation}
\end{definition}

\begin{definition}\label{def:hamming}
\citep{ghanbari2019} The integral Hamming distance between two fuzzy numbers $\tn M$ and $\tn N$ is given by
\begin{equation}\label{eq:hamming}
d(\tn M,\tn N)=\int_{-\infty}^{\infty}|\tn M(z)-\tn N(z)|\,dz.
\end{equation}
\end{definition}

\begin{definition}\label{def:kerre}
\citep{wang1,ghanbari2019} Let $\tn O=\widmax(\tn M,\tn N)$, where $\tn M$ and $\tn N$ are fuzzy numbers. Define the signed comparison quantity
\begin{equation}\label{eq:ordinary-r}
r(\tn M,\tn N)=d(\tn M,\tn O)-d(\tn N,\tn O).
\end{equation}
The Kerre comparison is then given by $\tn M\preceq_K\tn N$ if and only if $r(\tn M,\tn N)\geq0$. Strict preference requires $r>0$; equality $r=0$ need not imply identical fuzzy numbers. We use ``Kerre ordering'' in its conventional, descriptive sense: the resulting pairwise relation is not in general a transitive mathematical order.
\end{definition}

The explicit construction of the fuzzy maximum can be avoided by using modified Kerre's method proposed by Ghanbari et al. \citeyearpar{ghanbari2019}. For TFNs, the following result expresses the signed comparison quantity directly in terms of their membership functions.

\begin{theorem}[Integral formula for modified Kerre's method \citep{ghanbari2019}]\label{thm:old}
For $\tn M=(a/b/c)$ and $\tn N=(a'/b'/c')$ with $b\le b'$,
\begin{equation}\label{eq:old-integral}
\begin{split}
r(\tn M,\tn N)
={}&\int_{\min(a,a')}^{b}(\tn M-\tn N)\,dz
+\int_b^{b'}|\tn M-\tn N|\,dz\\
&+\int_{b'}^{\max(c,c')}(\tn N-\tn M)\,dz.
\end{split}
\end{equation}
\end{theorem}

\subsection{Hesitant fuzzy numbers and component matching}

A single fuzzy number may not adequately represent uncertainty when several membership functions are considered plausible for the same quantity. Hesitant fuzzy numbers provide a representation of such alternatives. We restrict our attention to triangular components with a common mode, as described below.

\begin{definition}\label{def:hfn}
\citep{ranjbar2020,ranjbar2022} An HFN of characteristic $p$ comprises $p$ fuzzy-number components $\tn M^1,\ldots,\tn M^p$ whose $1$-cuts have a nonempty intersection. A triangular HFN therefore consists of TFNs sharing a common mode, say $\tn M^s=(a_s/b/c_s)$.
\end{definition}

\begin{revised}
\paragraph{Matching convention and representation}
Our comparison acts on an \emph{ordered component list} $[\tn M^1,\ldots,\tn M^p]$ of fixed characteristic $p$; multiplicities are retained. To make this list unique when sorting keys tie, we order TFNs lexicographically by
\begin{equation}\label{eq:lexkey}
K(a/b/c)=\bigl((a+4b+c)/6,\ a,\ c\bigr).
\end{equation}
This rule refines the linear key $\kappa=(a+4b+c)/6$ by breaking its ties. For unequal characteristics, one must \emph{first} specify and fix a normalization/replication policy (optimistic or pessimistic, as in \citealp{ranjbar2022}); different policies can produce different comparisons. All mathematical and experimental statements below refer to a common fixed characteristic and a fixed matching policy. A list-based rule is not automatically invariant under arbitrary replication of components or arbitrary permutations of tied $\kappa$ values.

For any $j$ we write $\tn c_j^s=(c_j^{L,s}/c_j/c_j^{R,s})$, with a mode $c_j$ independent of $s$. We assume every cost list has been sorted by $K$; coordinatewise addition with $x\ge0$ preserves this lexicographic ordering because the vector of keys is additive and the lexicographic nonnegative cone is closed under addition and nonnegative scaling. In particular,
\begin{equation}\label{eq:hfn-obj}
\tn f(x)=[\tn f^1(x),\ldots,\tn f^p(x)],\qquad
\tn f^s(x)=\bigl((c^{L,s})^Tx\,/\,c^Tx\,/\,(c^{R,s})^Tx\bigr).
\end{equation}
The comparison uses the same component indices for two objective values. The HFN fuzzy maximum is also componentwise, in the sense of \citet{ranjbar2022}.
\end{revised}

The preceding definitions and matching convention provide the basis for extending modified Kerre's method from individual TFNs to triangular HFNs in the next section.

\section{Modified Kerre's method for hesitant fuzzy numbers}\label{sec:comparison}
Let $(t)_+=\max\{t,0\}$.
\begin{theorem}[Unified comparison formula]\label{thm:closed}
Let $\tn M=(a/b/c)$ and $\tn N=(a'/b'/c')$ be TFNs with $b\le b'$ and
$D=(b'-a')+(c-b)>0$. Then
\begin{equation}\label{eq:closed}
r(\tn M,\tn N)=\frac{c-a}{2}+\frac{c'-a'}{2}-\frac{[(c-a')_+]^2}{(b'-a')+(c-b)}.
\end{equation}
If $b>b'$, evaluate $r(\tn M,\tn N)=-r(\tn N,\tn M)$.
\end{theorem}
\begin{proof}
When $c>a'$, the decreasing right arm of $\tn M$ and the increasing left arm of $\tn N$ intersect with height $h=(c-a')/D$. Integrating \eqref{eq:old-integral} over the two arms gives the sum of both triangular areas minus $h(c-a')$. When $c\le a'$, the cross-arm overlap vanishes, and \eqref{eq:old-integral} equals the sum of the two triangular areas. Both cases yield \eqref{eq:closed}. Antisymmetry follows directly from \eqref{eq:ordinary-r}.
\end{proof}
\begin{revised}
\begin{remark}[Zero denominator]\label{rem:degenerate-formula}
If $D=0$ with $b\le b'$, then $c=b$ and $a'=b'$, hence $c\le a'$. The two TFN supports have disjoint interiors, and the integral gives
\begin{equation}\label{eq:Dzero}
r(\tn M,\tn N)=\tfrac12[(c-a)+(c'-a')].
\end{equation}
Thus \eqref{eq:Dzero}, rather than the undefined fraction $0/0$, is used in computations. When both numbers are crisp singletons, their membership functions vanish almost everywhere, so the integral Hamming expression gives $d=0$ and therefore $r=0$ regardless of their distinct locations. On a domain including distinct crisp singletons, $d$ is consequently only a \emph{pseudometric}, not a separating metric. Hence the comparison does \emph{not} recover the ordinary order of crisp real numbers; this is intrinsic to \eqref{eq:ordinary-r}.
\end{remark}
\end{revised}

\begin{definition}\label{def:hkerre}
For two matched lists $M=[\tn M^s]_{s=1}^p$ and $N=[\tn N^s]_{s=1}^p$, let
$O=[\widmax(\tn M^s,\tn N^s)]_{s=1}^p$ and
$d_H(M,N)=p^{-1}\sum_{s=1}^p d(\tn M^s,\tn N^s)$. The hesitant Kerre comparison is defined by
\begin{equation}\label{eq:rH-def}
r_H(M,N)=d_H(M,O)-d_H(N,O),\qquad
M\preceq_H N\iff r_H(M,N)\ge0.
\end{equation}
Strict comparison $M\prec_HN$ means $r_H(M,N)>0$.
\end{definition}
\begin{theorem}[Componentwise formula]\label{thm:component}
For matched HFNs of characteristic $p$,
\begin{equation}\label{eq:rH}
r_H(M,N)=\frac1p\sum_{s=1}^p r(\tn M^s,\tn N^s).
\end{equation}
Each term for triangular components is obtained from \eqref{eq:closed}--\eqref{eq:Dzero}; evaluation costs $O(p)$ arithmetic operations.
\end{theorem}
\begin{proof}
The distance and fuzzy maximum are componentwise by definition. Substitution into \eqref{eq:rH-def}, followed by \eqref{eq:ordinary-r}, yields \eqref{eq:rH}.
\end{proof}
\begin{remark}
The distance used here does not include a support-dependent normalization. Thus \eqref{eq:rH} is an explicitly specified, unnormalized comparison and must not be confused with a normalized HFN distance using unequal pairwise factors. For $p=1$, it reduces to the formula for modified Kerre's method in \citet{ghanbari2019}.
\end{remark}
\begin{revised}
\begin{example}[Why tie-breaking matters]\label{ex:tiebreak}
Take $M=[(-6/0/3),(-4/0/1)]$ and $N=[(-3/-2/-1),(-3/-2/7)]$.
The two components of $M$ have the same $\kappa=-1/2$. With the displayed $N$ order, the first $M$ ordering gives $r_H(M,N)\approx-0.06044$, whereas reversing those two components gives $r_H(M,N)\approx+0.03333$. Thus sorting only by $\kappa$ does not define a unique comparison. Rule \eqref{eq:lexkey} eliminates this ambiguity for a fixed component-list representation.
\end{example}
\end{revised}

\section{Properties of the Kerre ordering in optimization}\label{sec:properties}
Let $X$ in \eqref{eq:problem} be nonempty and compact. For $x,y\in X$, set
\begin{equation}\label{eq:delta}
\D(x,y)=r_H(\tn f(y),\tn f(x)).
\end{equation}
Thus $\D(x,y)>0$ means that $y$ strictly defeats $x$ in the Kerre comparison. We call $x^*\in X$ \emph{Kerre-optimal} if $\D(x^*,y)\le0$ for every $y\in X$. Define
\begin{equation}\label{eq:ranking}
R_H(x)=\frac1p\sum_{s=1}^p\frac{(c^{L,s}+2c+c^{R,s})^Tx}{4}.
\end{equation}
\begin{theorem}[Local derivative]\label{thm:gradient}
If every component $\tn f^s(x)$ has strictly positive width at $x\in X$, then $\D(x,\cdot)$ is differentiable at $y=x$ (relative to the affine parameters), and
\begin{equation}\label{eq:gradient}
\left.\nabla_y\D(x,y)\right|_{y=x}=-2\nabla R_H.
\end{equation}
\end{theorem}
\begin{proof}
For the branch in which the first mode is no larger than the second, differentiation of \eqref{eq:closed} with respect to the first triple $(a,b,c)$ at coincident TFNs of positive total width gives $(-1/2,-1,-1/2)$. For the branch with the first mode larger, antisymmetry and the same formula with the arguments reversed give the \emph{same} limiting derivative. Thus the branches agree to first order, and the derivative is $-2$ times that of $(a+2b+c)/4$. Averaging over $s$ and applying the affine dependence in \eqref{eq:hfn-obj} gives \eqref{eq:gradient}.
\end{proof}
\begin{theorem}[Necessary optimality condition]\label{thm:necessary}
If $x^*$ is Kerre-optimal and every $\tn f^s(x^*)$ has positive width, then
\begin{equation}\label{eq:ranklp}
x^*\in\operatorname*{arg\,min}_{x\in X} R_H(x).
\end{equation}
\end{theorem}
\begin{proof}
If $R_H(y)<R_H(x^*)$ for some $y\in X$, let $x(t)=x^*+t(y-x^*)$ for small $t>0$. By \eqref{eq:gradient},
$\D(x^*,x(t))=-2t(R_H(y)-R_H(x^*))+o(t)>0$, contrary to Kerre optimality.
\end{proof}
\begin{revised}
\begin{corollary}[Conditional uniqueness]\label{cor:unique}
Suppose \eqref{eq:ranklp} has a unique solution $x_R$ and all Kerre-optimal points (if any) have positive-width components. Then every Kerre-optimal point equals $x_R$. Consequently, if a point defeats $x_R$, no Kerre-optimal point exists \emph{under this nondegeneracy condition}.
\end{corollary}
\begin{proof}
By Theorem~\ref{thm:necessary}, any Kerre-optimal point must minimize $R_H$; uniqueness gives the claim.
\end{proof}
\begin{example}[Counterexample without nondegeneracy]\label{ex:zero}
Consider the $p=1$ problem
\begin{equation}\label{eq:zero-ex}
\min_{0\le x\le1}(-5/-1/6.9)x.
\end{equation}
Here $R_H(x)=-0.025x$ has the unique minimizer $x_R=1$, but for all $y\in[0,1]$,
\begin{equation}\label{eq:zero-eval}
\D(0,y)=r((-5y/-y/6.9y),(0/0/0))
=-0.07658227848\,y\le0.
\end{equation}
Thus $0$ is Kerre-optimal although $0\ne x_R$; indeed $x_R$ is defeated by $0$. Uniqueness of the ranking minimizer alone therefore does not determine the Kerre optimum; the failure is caused by the zero-width objective at $x=0$.
\end{example}
\end{revised}

\begin{theorem}[Concave--convex structure]\label{thm:shape}
For $x\in X$, write $\mathcal R_-(x)=\{y\in X:c^Ty\le c^Tx\}$ and $\mathcal R_+(x)=\{y\in X:c^Ty\ge c^Tx\}$. For positive component widths throughout the relevant expressions, $\D(x,\cdot)$ is concave on $\mathcal R_-(x)$ and convex on $\mathcal R_+(x)$.
\end{theorem}
\begin{proof}
On $\mathcal R_-(x)$ each term of \eqref{eq:rH} equals an affine function $W_s(y)$ minus
$[(u_s(y))_+]^2/D_s(y)$, where $u_s,D_s$ are affine and $D_s>0$. The map $(v,D)\mapsto v^2/D$ is convex for $v\ge0,D>0$ and is nondecreasing in $v$. Composition with the convex positive-part map gives a convex fraction. Hence $\D(x,\cdot)$ is concave. The reverse-mode region follows by antisymmetry, yielding convexity.
\end{proof}
\begin{revised}
\begin{remark}[Boundary cases]\label{rem:perspective}
If $D_s(y)=0$, the term is defined by its continuous extension from \eqref{eq:Dzero}. Indeed, in the branch with $b\le b'$, the overlap quantity $u=(c-a')_+$ satisfies $0\le u\le D=(b'-a')+(c-b)$, since $c-a'=D-(b'-b)$. Hence $0\le u^2/D\le D$ for $D>0$, which proves that the correction tends to zero as $D\downarrow0$. The reversed-mode branch is analogous. This justifies the closed convex-perspective extension and thus preserves the stated concavity/convexity on boundary points. Numerical solvers should evaluate the zero-denominator branch explicitly.
\end{remark}
\begin{corollary}[Valid certificate at a positive-width ranking minimizer]\label{cor:certificate}
Let $x_R$ minimize $R_H$ on $X$, and suppose all $\tn f^s(x_R)$ have positive width. Then
\begin{equation}\label{eq:minus-cert}
\D(x_R,y)\le0\quad (y\in\mathcal R_-(x_R)),
\end{equation}
and $x_R$ is Kerre-optimal if and only if
\begin{equation}\label{eq:finite-cert}
\D(x_R,v)\le0\quad\text{for every vertex }v\text{ of }\mathcal R_+(x_R).
\end{equation}
\end{corollary}
\begin{proof}
Concavity on $\mathcal R_-(x_R)$ and Theorem~\ref{thm:gradient} give
$\D(x_R,y)\le-2\nabla R_H^T(y-x_R)\le0$.
On $\mathcal R_+(x_R)$ a continuous convex function attains a maximum at a vertex of the compact polytope.
\end{proof}
\begin{remark}[General certificates]
If $x_R$ has a zero-width component, \eqref{eq:minus-cert} need not hold and both region maxima must be checked directly: maximize the concave function on $\mathcal R_-(x_R)$ and evaluate the vertices of $\mathcal R_+(x_R)$. Failure to find a challenger by a heuristic is \emph{not} an exact certificate.
\end{remark}
\end{revised}

\begin{proposition}[Non-transitivity]\label{prop:cycle}
The strict Kerre ordering of triangular fuzzy numbers is not transitive.
\end{proposition}
\begin{proof}
Let $A=(-8.66/-0.81/9.53)$, $B=(-9.87/3.03/4.42)$ and $C=(-4.67/-2.83/8.67)$. By \eqref{eq:closed},
$r(A,B)=0.0455077$, $r(B,C)=0.2723607$ and $r(C,A)=0.2441266$, so $A\prec_KB\prec_KC\prec_KA$.
\end{proof}

\begin{remark}[Genuinely hesitant non-transitivity]
The failure of transitivity is not restricted to characteristic $p=1$. For example, for each $T\in\{A,B,C\}$ in the preceding proof, form a canonically sorted two-component HFN $T_H=[T^{(0.01)},\,T]$, where $T^{(\eta)}=(a_T-\eta/b_T/c_T+\eta)$. Each pair of its components shares the mode and the two components are distinct. Formula~\eqref{eq:rH} gives
\[
r_H(A_H,B_H)\approx0.0458,\qquad
r_H(B_H,C_H)\approx0.2718,\qquad
r_H(C_H,A_H)\approx0.2442,
\]
so the strict comparison cycles among genuinely two-component HFNs. (The displayed values are rounded; the sign is what matters.)
\end{remark}

The comparison can therefore cycle, and a globally undefeated point need not exist. Define the \emph{worst-case defeat margin}
\begin{equation}\label{eq:phi}
\phi(x)=\max_{y\in X}\D(x,y)\ge0.
\end{equation}
Since $y=x$ is feasible, $\phi(x)=0$ if and only if $x$ is Kerre-optimal. By continuity and compactness, $\phi$ achieves a minimum on $X$. The structure in Theorem~\ref{thm:shape} allows one concave maximization on $\mathcal R_-(x)$ and a vertex maximum on $\mathcal R_+(x)$ when exact computation is tractable.
\begin{remark}
For disjoint supports, the overlap correction in \eqref{eq:closed} vanishes. The margin $r$ is then determined by triangle widths, not by the distance between their modes. Consequently the magnitude of $r$ should not be interpreted as a universally calibrated measure of economic improvement.
\end{remark}

\section{Search algorithms}\label{sec:alg}
\rev{The local-search design below follows the comparison-driven VNS line of work initiated for fuzzy linear programming \citep{ghanbari2019}, extended to fuzzy quadratic and fractional objectives \citep{ghanbariquad,alsaad2024fractional}, and used in application-specific neighborhood designs \citep{sohrabi2024portfolio,rahdar2025terminal}. The HFN component matching and the resulting optimization analysis, however, are formulated specifically for the present model.}
\subsection{Four structured local subproblems}
Let $x^k\in X$, let $y=x^k+s$, and abbreviate
$w_s=(c^{R,s}-c^{L,s})^Tx^k$,
$\bar c^L=p^{-1}\sum_sc^{L,s}$ and $\bar c^R=p^{-1}\sum_sc^{R,s}$.
We seek a challenger with $\D(x^k,y)>0$.

\paragraph{(H1): increasing mode}
For $c^Ty\ge c^Tx^k$ consider
\begin{equation}\label{eq:H1}
\text{(H1)}\qquad \max\{\D(x^k,y):y\in\mathcal R_+(x^k)\}.
\end{equation}
\begin{revised}
This is a \emph{convex maximization} problem: a global maximum occurs at a vertex, but successive first-order linearizations alone do not generally locate that vertex. The inexpensive iteration
\begin{equation}\label{eq:H1heur}
y^{i+1}\in\operatorname*{arg\,max}_{y\in\mathcal R_+(x^k)}\nabla_y\D(x^k,y^i)^Ty
\end{equation}
is therefore a heuristic (with optional vertex restarts), not an exact LP reformulation of (H1). The gradient-based step is used only at points where the gradient exists; at nondifferentiable boundary points a valid subgradient-based ascent model or a restart is needed. In particular, if $x^k=x_R$ is the ranking minimizer, the initial linearization at $y^0=x_R$ may return $x_R$ and stall even if $x_R$ can be defeated elsewhere. A genuine optimality certificate uses \eqref{eq:finite-cert} when its hypotheses hold.
\end{revised}
\revb{In our implementation, \eqref{eq:H1heur} is started at $y^0=x^k$ and takes full LP steps while $\D(x^k,\cdot)$ increases, for at most $q$ steps. On the boundary $c^Ty=c^Tx^k$ the one-sided derivative of the branch valid on $\mathcal R_+(x^k)$ is used, which is a subgradient of the convex restriction. VNS-HK uses no restarts for (H1); TS-HK adds the vertex-start trials described in Section~\ref{sec:ts}.}

\paragraph{(H2): non-increasing mode}
When $c^Ty\le c^Tx^k$, the unified comparison gives
\begin{equation}\label{eq:H2}
\begin{aligned}
\text{(H2)}\qquad\max_{s}\ \frac1p\sum_{\ell=1}^p\Biggl[&w_\ell+
\frac{(c^{R,\ell}-c^{L,\ell})^Ts}{2}
-\frac{\bigl[\pos{w_\ell+(c^{R,\ell})^Ts}\bigr]^2}
{w_\ell+(c^{R,\ell}-c)^Ts}\Biggr],\\
&x^k+s\in\mathcal R_-(x^k),
\end{aligned}
\end{equation}
with the zero-denominator convention of Remark~\ref{rem:degenerate-formula}.
\begin{revised}
By Theorem~\ref{thm:shape}, this is a concave maximization over a polytope, and Frank--Wolfe steps \citep{frank} can be based on LP oracles followed by line searches. Its iterative solution is approximate unless a certified stopping condition is met. The positive-part expression already includes mixed overlapping and disjoint components.
\end{revised}

\paragraph{(H3): all components disjoint}
If $(c^{R,s})^Ty\le(c^{L,s})^Tx^k$ for every $s$, the overlap term vanishes. We may solve
\begin{equation}\label{eq:H3}
\text{(H3)}\quad\max_{y\in X}\ \tfrac12(\bar c^R-\bar c^L)^Ty
\quad\text{s.t. }(c^{R,s})^Ty\le(c^{L,s})^Tx^k\ (s=1,\ldots,p),\ c^Ty\le c^Tx^k.
\end{equation}
\begin{revised}
(H3) is an LP and is a useful special-case oracle; it is not required for mathematical coverage because the zero-overlap case is already included in (H2).
\end{revised}

\paragraph{(H4): equal modes}
For $c^Ty=c^Tx^k$, the comparison is linear and we solve
\begin{equation}\label{eq:H4}
\text{(H4)}\qquad \min_{y\in X}\ \tfrac12(\bar c^L+\bar c^R)^Ty
\quad\text{s.t. }c^Ty=c^Tx^k.
\end{equation}
\begin{revised}
Each local-search call returns the best \emph{evaluated} challenger among the solutions or approximate solutions of (H1)--(H4), always re-evaluated by \eqref{eq:delta}. With at most $q$ LP oracle calls for each of (H1) and (H2), plus one LP each for (H3) and (H4), the nominal count is at most $2q+2$ LPs per local-search call; this does not include all line-search evaluations, vertex enumeration, restarts or rejected infeasible trials. \revb{In our experiments $q=6$.}
\end{revised}

\subsection{Variable neighborhood search}
VNS \citep{hansen} combines shaking and local improvement. A sampled neighboring point is $x'=x+\alpha d\in X$ with $(t-1)\varepsilon<\alpha\|d\|\le t\varepsilon$. The implementation of \citet{ghanbari2019} projects a random direction onto the null space of the active constraints and limits $\alpha$ by a feasibility ratio test. \emph{This shaking rule must have a fallback at fully determined vertices:} if the active constraint matrix has full column rank, its null space is $\{0\}$, although the feasible tangent cone may contain nonzero directions. For example, at $x_R=(0,267/75)$ of Example~\ref{ex:old}, the active rows $(-1,0)$ and $(42,75)$ are linearly independent, but $d=(1,-1)$ is a feasible one-sided direction for sufficiently small positive steps. A generally feasible alternative is to choose another $z\in X$ and set
\[
x'=(1-\theta)x+\theta z,\qquad 0<\theta\le1,
\]
with $\theta$ selected to meet the intended neighborhood radius whenever that annulus is nonempty. Convexity guarantees $x'\in X$. \revb{Our implementation uses the following two-stage rule. A step length $\alpha$ is drawn uniformly from $((t-1)\varepsilon,t\varepsilon]$. Stage~1 applies the null-space rule and accepts $x'=x+\alpha d$ if the ratio test allows the step $\alpha$. Otherwise (the projected direction vanishes, or the ratio test cannot reach the annulus) Stage~2 takes $z$ as an optimal vertex of a linear program over $X$ with a random Gaussian objective and sets $\theta=\min\{1,\alpha/\|z-x\|\}$; this costs one additional LP. In the experiments of Section~\ref{sec:experiments}, Stage~2 was used in 86\% of the shaking calls of VNS-HK and 67\% of those of TS-HK, because the iterates are frequently vertices.} The VNS framework below assumes a feasible shaking oracle rather than requiring a nonzero null-space direction. The procedure is:
\begin{algorithm}[H]
\caption{Variable neighborhood search (VNS-HK)}\label{alg:vns}
\begin{algorithmic}[1]
\Require Feasible $x_0$, $t_{\max}$, $\mathrm{maxiter}$, $\varepsilon$
\For{$K=1,\ldots,\mathrm{maxiter}$}
 \State $t\gets1$
 \While{$t\le t_{\max}$}
  \State Choose a feasible shaken point $x_1\in N_t(x_0)$
  \State $x_2\gets$ best evaluated candidate from (H1)--(H4) centered at $x_1$
  \If{$\D(x_0,x_2)>0$}
    \State $x_0\gets x_2$; \textbf{break}
  \Else
    \State $t\gets t+1$
  \EndIf
 \EndWhile
\EndFor
\State \Return $x_0$
\end{algorithmic}
\end{algorithm}
\begin{revised}
Because the Kerre relation is non-transitive, the final VNS point is an accepted-move heuristic output and should not be described as globally optimal without an independent certificate.
\end{revised}

\subsection{Tabu search}\label{sec:ts}
Tabu search \citep{glover} uses a short-term memory of recently visited objective values. The candidate list $\mathcal C(x)$ contains (H1)--(H4) candidates generated at $x$ and at $n_s$ shaken points, augmented by \revb{two vertex-start trials at each of these points: two Frank--Wolfe steps on $\D(\cdot,\cdot)$ over $X$ started from the minimizers of $(\bar c^L)^Ty$ and of $(\bar c^L-\bar c^R)^Ty$}. A candidate is tabu when its objective representation agrees \revb{(every parameter within $10^{-6}(1+\max|\tn f(x_0)|)$)} with one of the last $\tau$ visited objective representations. The best admissible candidate may be accepted without improving the current point.
\begin{algorithm}[H]
\caption{Tabu search (TS-HK)}\label{alg:ts}
\begin{algorithmic}[1]
\Require Feasible $x_0$, tenure $\tau$, $n_s$, $\mathrm{maxiter}$
\State $V\gets\{x_0\}$, $x\gets x_0$
\For{$K=1,\ldots,\mathrm{maxiter}$}
 \State Build the finite evaluated candidate list $\mathcal C(x)$
 \State Remove tabu candidates from $\mathcal C(x)$
 \If{$\mathcal C(x)=\varnothing$} \State \textbf{break} \EndIf
 \State $x\gets\operatorname*{arg\,max}_{y\in\mathcal C(x)}\D(x,y)$
 \State $V\gets V\cup\{x\}$; update the tabu list
\EndFor
\State \Return $x^*\in\operatorname*{arg\,min}_{v\in V}\max_{u\in V}\D(v,u)$
\end{algorithmic}
\end{algorithm}
\begin{revised}
The visited-set return rule is a \emph{sample minimax} criterion; it is not the exact global margin $\phi$ in \eqref{eq:phi}. Memory discourages short cycles but does not mathematically exclude cycles longer than the tabu tenure. If the finite candidate list contains no challenger, this gives only a heuristic stopping condition. To certify $x_R$, one must meet the hypotheses of Corollary~\ref{cor:certificate} and check all relevant vertices, or globally solve both region maximizations in the general case.
\end{revised}

\section{Numerical experiments}\label{sec:experiments}
\begin{revisedb}
\paragraph{Implementation and reproducibility}
All tables in this section were computed with a Python implementation (NumPy, SciPy and the HiGHS LP solver) that follows Sections~\ref{sec:prelim}--\ref{sec:alg}: component lists are sorted by \eqref{eq:lexkey}; $r$ is evaluated by \eqref{eq:closed}, the zero-denominator branch \eqref{eq:Dzero} and antisymmetry; shaking uses the two-stage rule of Section~\ref{sec:alg}; (H1) is treated by \eqref{eq:H1heur} as a heuristic. The parameters are $t_{\max}=2$, $q=6$, $\tau=7$, $n_s=2$ and $\varepsilon=0.1\|x_R\|$; all random seeds are fixed. Run times were measured on a two-core machine on which a second process was running during part of the runs, and are indicative.

Formula \eqref{eq:closed} was checked against a grid evaluation of \eqref{eq:ordinary-r}, with the fuzzy maximum computed from its definition, on 400 random TFN pairs of positive width; the largest relative discrepancy was $1.2\times10^{-6}$. All analytic values printed in Examples~\ref{ex:tiebreak} and \ref{ex:zero}, Proposition~\ref{prop:cycle} and the subsequent remark, and Proposition~\ref{prop:oldnonexist} were checked numerically and agree with the printed digits. RF denotes the minimizer $x_R$ of \eqref{eq:ranklp}.

\paragraph{Validation of the instance classification}
For every generated problem we checked the hypotheses of Proposition~\ref{prop:degenerate-check}: (i) positivity of all spreads $c_j^{R,s}-c_j^{L,s}$; (ii) uniqueness of $x_R$, by a sufficient test based on complementary slackness: every optimal solution of \eqref{eq:ranklp} satisfies $x_j=0$ where the reduced cost is positive and $A_ix=b_i$ where the dual multiplier is positive, and $x_R$ is unique if these equations have full column rank; (iii) since $0\in X$ in all generated problems, an explicit feasible $y$ with $\D(0,y)>0$. In every problem $y=x_R$ already defeats $0$, except when $x_R=0$.
\end{revisedb}

\subsection{A two-variable example with a rigorous nonexistence proof}
\begin{example}[Example IV.3 of \citet{ghanbari2019}]\label{ex:old}
Consider the $p=1$ instance
\begin{equation}\label{eq:oldexample}
\min\ (-95/3/17)x_1+(-69/-64/42)x_2,\quad
42x_1+75x_2\le267,\quad x_1,x_2\ge0.
\end{equation}
The unique ranking minimizer is $x_R=(0,3.56)$, with $\tn f(x_R)=(-245.64/-227.84/149.52)$. The point $y_1=(267/42,0)$ defeats $x_R$ with a margin of approximately $13.90$. \revb{Following, from $x_R$, the maximizer of $\D(x,\cdot)$ at each step gives the comparison cycle $y_1=(6.3571,0.0000)$, $y_2=(4.2522,1.1788)$, $y_3=(2.4574,2.1839)$, $y_4=(0.9271,3.0408)$ and back to $y_1$; the successive defeat margins are $13.90$, $7.30$, $6.22$, $5.31$ and $6.23$ (coordinates and margins are rounded). Started from $x_0=(1,3)$, VNS-HK accepts 1 move and stops at $x_R$; TS-HK visits 16 points and returns $y_3$.}
\end{example}
\begin{revised}
\begin{proposition}[Nonexistence for Example~\ref{ex:old}]\label{prop:oldnonexist}
Problem \eqref{eq:oldexample} has no Kerre-optimal solution.
\end{proposition}
\begin{proof}
Both triangular cost coefficients in \eqref{eq:oldexample} have strictly positive widths. As $x\ge0$, the objective width is strictly positive at every feasible $x\ne0$. By Theorem~\ref{thm:necessary} and uniqueness of $x_R$, any nonzero Kerre-optimal point would equal $x_R$; however $y_1$ defeats $x_R$. The only remaining candidate is $x=0$. Direct use of \eqref{eq:closed} gives
$\D(0,x_R)=r(\tn f(x_R),(0/0/0))\approx138.3362>0$, so $0$ is also defeated. Hence no Kerre-optimal solution exists.
\end{proof}
\end{revised}
\begin{table}[!htbp]\centering\small
\caption{Two-variable example: objective values and exact worst-case defeat margins.}\label{tab:example}
\begin{tabular}{lll}\toprule
Solution & Objective value & $\phi$\\\midrule
\revb{RF, $(0.00,3.56)$} & \revb{$(-245.6/-227.8/149.5)$} & \revb{13.90}\\
\revb{\citep{ghanbari2019}, $(6.36,0.00)$} & \revb{$(-603.9/19.1/108.1)$} & \revb{7.30}\\
\revb{VNS-HK, $(0.00,3.56)$} & \revb{$(-245.6/-227.8/149.5)$} & \revb{13.90}\\
\revb{TS-HK, $(2.46,2.18)$} & \revb{$(-384.1/-132.4/133.5)$} & \revb{5.31}\\\bottomrule
\end{tabular}
\end{table}

\subsection{Random instances of increasing size}
As in \citet{ghanbari2019}, the simulation generated three numbers in $[-100,50]$ and sorted them into TFN costs. Additional components of the same hesitant cost used the same mode with left and right spreads multiplied by random factors from $[0.5,1.5]$. The constraints used $A_{ij}\in[0,100]$ and $b=Au$ with $u_j\in[1,5]$. The tests comprise ten dimensions from \citet{ghanbari2019} and three larger instances, up to $200\times5000$. Both heuristics start from the same random feasible point and use $\mathrm{maxiter}=10$.
\begin{table}[!htbp]\centering\scriptsize
\caption{\revb{Random instances ($p=3$): time in seconds and number of LPs. The ``heuristic'' column is the time of a challenger search at $x_R$, which is not an exact certificate.}}\label{tab:random}
\setlength{\tabcolsep}{4pt}
\begin{adjustbox}{max width=\linewidth}
\begin{tabular}{lrrrrrrrr}\toprule
& RF & \multicolumn{2}{c}{VNS-HK} & \multicolumn{2}{c}{TS-HK} & heuristic & \multicolumn{2}{c}{$|r_H|$ vs. RF} \\
Dimension & time & time & LPs & time & LPs & time & VNS & TS \\\midrule
\revb{$15\times30$} & \revb{0.003} & \revb{0.36} & \revb{129} & \revb{1.04} & \revb{377} & \revb{0.14} & \revb{0.000} & \revb{0.000}\\
\revb{$20\times40$} & \revb{0.003} & \revb{0.34} & \revb{127} & \revb{1.26} & \revb{365} & \revb{0.23} & \revb{0.000} & \revb{0.000}\\
\revb{$15\times50$} & \revb{0.002} & \revb{0.33} & \revb{128} & \revb{1.03} & \revb{373} & \revb{0.25} & \revb{0.000} & \revb{0.000}\\
\revb{$20\times70$} & \revb{0.003} & \revb{0.40} & \revb{134} & \revb{1.45} & \revb{386} & \revb{0.25} & \revb{0.000} & \revb{0.000}\\
\revb{$50\times100$} & \revb{0.005} & \revb{0.62} & \revb{123} & \revb{2.33} & \revb{396} & \revb{0.49} & \revb{0.000} & \revb{0.000}\\
\revb{$20\times200$} & \revb{0.005} & \revb{0.75} & \revb{138} & \revb{2.30} & \revb{397} & \revb{0.62} & \revb{0.000} & \revb{0.000}\\
\revb{$30\times300$} & \revb{0.012} & \revb{1.59} & \revb{138} & \revb{3.89} & \revb{399} & \revb{0.74} & \revb{0.000} & \revb{0.000}\\
\revb{$20\times500$} & \revb{0.012} & \revb{1.34} & \revb{131} & \revb{3.59} & \revb{383} & \revb{0.72} & \revb{0.000} & \revb{0.000}\\
\revb{$20\times700$} & \revb{0.012} & \revb{1.50} & \revb{118} & \revb{5.44} & \revb{417} & \revb{1.26} & \revb{0.000} & \revb{0.000}\\
\revb{$50\times1000$} & \revb{0.040} & \revb{4.99} & \revb{133} & \revb{15.81} & \revb{406} & \revb{2.84} & \revb{0.000} & \revb{0.000}\\
\revb{$100\times2000$} & \revb{0.15} & \revb{20.37} & \revb{130} & \revb{79.74} & \revb{420} & \revb{12.97} & \revb{0.158} & \revb{0.000}\\
\revb{$150\times3000$} & \revb{0.49} & \revb{55.46} & \revb{133} & \revb{178.66} & \revb{428} & \revb{29.60} & \revb{0.000} & \revb{0.000}\\
\revb{$200\times5000$} & \revb{1.04} & \revb{146.03} & \revb{144} & \revb{456.19} & \revb{442} & \revb{87.50} & \revb{41.766} & \revb{0.000}\\\bottomrule
\end{tabular}
\end{adjustbox}
\par\medskip\raggedright\footnotesize
\revb{The margins $\D(x_0,x^*_{\rm VNS})$ gained over the starting point are, in row order: $4556,6054,8023,9376,15199,33478,49676,90003,105816,151969,273104,363388,726803$.}
\end{table}
\begin{revisedb}
TS-HK returns the ranking minimizer itself in all 13 problems, and VNS-HK in 11 of them: the relative distance $\|x^*-x_R\|/\|x_R\|$ is below $10^{-13}$, so the solution vectors coincide and the objective values are not merely Kerre-indifferent. In the remaining 2 problems ($100\times2000$, $200\times5000$) VNS-HK stopped after $\mathrm{maxiter}=10$ at a point at relative distance $0.025$ and $0.118$ from $x_R$; these points are defeated by $x_R$ (margins $0.16$ and $41.77$), so more iterations would be needed there. In all 13 problems the spreads are positive, $x_R$ is unique by the complementary-slackness test, $x_R$ has positive width and $0$ is defeated by $x_R$; hence, by Corollary~\ref{cor:unique} and Proposition~\ref{prop:degenerate-check}, $x_R$ is the only candidate for Kerre optimality. The challenger search found no point defeating $x_R$ (largest margin found: $8.25\times10^{-11}$, at rounding level), but this is a heuristic stopping condition and \emph{not} a proof that $x_R$ is Kerre-optimal; an exact certificate would require the vertex check \eqref{eq:finite-cert}, which is not tractable at these sizes.

VNS-HK needed 118--144 LPs and TS-HK 365--442 LPs. Run times grow from $0.36$ to $146$ seconds for VNS-HK and from $1.04$ to $456$ seconds for TS-HK. These counts include the additional LP that the two-stage shaking rule solves whenever Stage~2 is used.
\end{revisedb}

\subsection{Small instances with no Kerre-optimal solution: exact margins}\label{sec:small}
\begin{revisedb}
Random problems of sizes $1\times2$, $2\times4$, $3\times6$ and $5\times10$ were generated until five problems with $\phi(x_R)>0$ were found for each size; this required $693$ problems. For these sizes $\phi$ is computed as described in \ref{app:checks}: the concave maximization on $\mathcal R_-(x)$ by the Frank--Wolfe method, with the Frank--Wolfe gap as an upper bound, and complete enumeration of the vertices of $\mathcal R_+(x)$. The reported values of $\phi$ are exact up to the Frank--Wolfe gap, which is at most $3.16\times10^{-6}$ in all 60 evaluations.

The validation checks give: positive spreads in 20 of 20 problems, a unique $x_R$ in 20, and $0$ feasible and defeated in 20. In problem 3 the ranking minimizer is $x_R=0$, which has zero width; there the only candidate of Theorem~\ref{thm:necessary} is $0$ itself, and $\phi(0)>0$ was computed directly on both regions. Hence, by Proposition~\ref{prop:degenerate-check}, \emph{none of the 20 problems has a Kerre-optimal solution}. VNS-HK used $\mathrm{maxiter}=10$ and TS-HK $\mathrm{maxiter}=15$, from the same random starting point; the mean run times were $0.20$ and $1.07$ seconds.
\end{revisedb}
\begin{table}[!htbp]\centering\small
\caption{\revb{Exact worst-case defeat margins $\phi$ for twenty small problems with no Kerre-optimal solution ($p=3$).}}\label{tab:small}
\setlength{\tabcolsep}{9pt}
\begin{tabular}{rrlrrr}\toprule
No. & & Dimension & RF & VNS-HK & TS-HK\\\midrule
\revb{1} && \revb{$1\times2$} & \revb{3.416} & \revb{3.416} & \revb{1.832}\\
\revb{2} && \revb{$1\times2$} & \revb{5.420} & \revb{5.420} & \revb{2.416}\\
\revb{3} && \revb{$1\times2$} & \revb{43.848} & \revb{41.802} & \revb{5.844}\\
\revb{4} && \revb{$1\times2$} & \revb{19.243} & \revb{14.241} & \revb{0.297}\\
\revb{5} && \revb{$1\times2$} & \revb{0.611} & \revb{0.611} & \revb{0.373}\\
\revb{6} && \revb{$2\times4$} & \revb{13.968} & \revb{13.968} & \revb{2.144}\\
\revb{7} && \revb{$2\times4$} & \revb{40.854} & \revb{0.044} & \revb{0.044}\\
\revb{8} && \revb{$2\times4$} & \revb{0.409} & \revb{0.409} & \revb{0.226}\\
\revb{9} && \revb{$2\times4$} & \revb{12.463} & \revb{12.463} & \revb{9.534}\\
\revb{10} && \revb{$2\times4$} & \revb{5.615} & \revb{5.615} & \revb{4.265}\\
\revb{11} && \revb{$3\times6$} & \revb{27.746} & \revb{15.683} & \revb{0.383}\\
\revb{12} && \revb{$3\times6$} & \revb{67.650} & \revb{34.744} & \revb{0.276}\\
\revb{13} && \revb{$3\times6$} & \revb{22.076} & \revb{22.076} & \revb{9.374}\\
\revb{14} && \revb{$3\times6$} & \revb{33.144} & \revb{0.0057} & \revb{0.0056}\\
\revb{15} && \revb{$3\times6$} & \revb{7.199} & \revb{0.049} & \revb{0.049}\\
\revb{16} && \revb{$5\times10$} & \revb{7.591} & \revb{7.591} & \revb{2.718}\\
\revb{17} && \revb{$5\times10$} & \revb{9.799} & \revb{0.534} & \revb{0.110}\\
\revb{18} && \revb{$5\times10$} & \revb{15.360} & \revb{10.225} & \revb{0.094}\\
\revb{19} && \revb{$5\times10$} & \revb{17.593} & \revb{0.0053} & \revb{0.0053}\\
\revb{20} && \revb{$5\times10$} & \revb{0.746} & \revb{0.388} & \revb{0.048}\\\bottomrule
\end{tabular}
\end{table}
\begin{revisedb}
The median margins are $13.22$ (RF), $5.52$ (VNS-HK) and $0.33$ (TS-HK); the median reductions relative to RF are $15\%$ for VNS-HK and $90\%$ for TS-HK.

\paragraph{Sign tests on unrounded data}
We use one-sided sign tests on the unrounded margins and count a pair as a tie when the two margins differ by at most $10^{-4}$, which is well above the accuracy of the computed values. TS-HK versus RF gives $20$ wins, $0$ losses and $0$ ties ($p=9.54\times10^{-7}$); TS-HK versus VNS-HK gives $18$ wins, $0$ losses and $2$ ties ($p=3.81\times10^{-6}$); VNS-HK versus RF gives $11$ wins, $0$ losses and $9$ ties ($p=4.88\times10^{-4}$). All three $p$-values are below $0.01$.
\end{revisedb}

\subsection{Larger instances with no Kerre-optimal solution: lower-bound comparisons}\label{sec:large}
\begin{revisedb}
For eight sizes between $15\times30$ and $100\times2000$, random problems were generated until four problems (three for $100\times2000$) were found in which a feasible $y$ with $\D(x_R,y)>0$ and $R_H(y)>R_H(x_R)$ exists; this gave $31$ problems among $341$ generated. In dimension $200\times5000$, no such problem was found among sixteen generated problems. The second inequality guards against points that defeat $x_R$ only because of LP tolerances; in all 31 problems the stored challenger satisfies the constraints with residual at most $1.05\times10^{-9}$.

The validation checks give: positive spreads in 31 of 31 problems, a unique $x_R$ with positive width in 31, and $0$ feasible and defeated by $x_R$ in 31. By Proposition~\ref{prop:degenerate-check}, \emph{none of the 31 problems has a Kerre-optimal solution}. This conclusion rests on double-precision evaluation of \eqref{eq:closed}; the margin $\D(x_R,y)$ divided by the largest absolute parameter of $\tn f(x_R)$ ranges from $1.21\times10^{-7}$ to $5.76\times10^{-3}$, and for the 9 problems with a ratio below $10^{-5}$ a verification in exact arithmetic would be desirable.

The values below are lower bounds $\widehat\phi(x)$ computed by a common sampled-challenger search (Frank--Wolfe on $\mathcal R_-(x)$, multistart from vertices, shaking) and over all points found for the other two solutions; true values can be larger, and differences between lower bounds are not certified differences between true worst-case margins.
\end{revisedb}
\begingroup\small\setlength{\tabcolsep}{3pt}
\begin{longtable}{r l rrr rr}
\caption{\revb{Lower bounds $\widehat\phi$ of the worst-case defeat margin and run times (s) on 31 larger problems with no Kerre-optimal solution ($p=3$).}}\label{tab:large}\\
\toprule
No. & Dimension & RF & VNS-HK & TS-HK & VNS time & TS time\\\midrule
\endfirsthead
\toprule No. & Dimension & RF & VNS-HK & TS-HK & VNS time & TS time\\\midrule
\endhead
\revb{1} & \revb{$15\times30$} & \revb{46.134} & \revb{0.183} & \revb{0.141} & \revb{0.3} & \revb{1.7}\\
\revb{2} & \revb{$15\times30$} & \revb{39.649} & \revb{39.649} & \revb{3.990} & \revb{0.2} & \revb{1.4}\\
\revb{3} & \revb{$15\times30$} & \revb{33.533} & \revb{33.533} & \revb{9.705} & \revb{0.3} & \revb{2.0}\\
\revb{4} & \revb{$15\times30$} & \revb{0.508} & \revb{0.090} & \revb{0.087} & \revb{0.3} & \revb{1.6}\\
\revb{5} & \revb{$20\times70$} & \revb{7.037} & \revb{0.973} & \revb{0.915} & \revb{0.5} & \revb{2.0}\\
\revb{6} & \revb{$20\times70$} & \revb{3.084} & \revb{0.041} & \revb{0.041} & \revb{0.4} & \revb{2.1}\\
\revb{7} & \revb{$20\times70$} & \revb{12.224} & \revb{0.321} & \revb{0.318} & \revb{0.4} & \revb{2.2}\\
\revb{8} & \revb{$20\times70$} & \revb{12.152} & \revb{0.533} & \revb{0.509} & \revb{0.4} & \revb{2.1}\\
\revb{9} & \revb{$50\times100$} & \revb{0.069} & \revb{0.0046} & \revb{0.0046} & \revb{0.7} & \revb{3.2}\\
\revb{10} & \revb{$50\times100$} & \revb{2.280} & \revb{0.0081} & \revb{0.0081} & \revb{0.8} & \revb{3.6}\\
\revb{11} & \revb{$50\times100$} & \revb{0.144} & \revb{0.0014} & \revb{0.0014} & \revb{0.8} & \revb{3.8}\\
\revb{12} & \revb{$50\times100$} & \revb{0.030} & \revb{0.0074} & \revb{0.0074} & \revb{0.8} & \revb{3.7}\\
\revb{13} & \revb{$20\times200$} & \revb{20.366} & \revb{0.460} & \revb{0.459} & \revb{0.7} & \revb{3.1}\\
\revb{14} & \revb{$20\times200$} & \revb{5.269} & \revb{0.302} & \revb{0.301} & \revb{0.6} & \revb{3.1}\\
\revb{15} & \revb{$20\times200$} & \revb{0.380} & \revb{0.220} & \revb{0.195} & \revb{1.1} & \revb{3.6}\\
\revb{16} & \revb{$20\times200$} & \revb{0.261} & \revb{0.280} & \revb{0.181} & \revb{0.8} & \revb{3.4}\\
\revb{17} & \revb{$30\times300$} & \revb{12.980} & \revb{2.769} & \revb{2.782} & \revb{1.0} & \revb{5.8}\\
\revb{18} & \revb{$30\times300$} & \revb{0.119} & \revb{0.017} & \revb{0.017} & \revb{1.3} & \revb{5.4}\\
\revb{19} & \revb{$30\times300$} & \revb{5.203} & \revb{6.773} & \revb{4.793} & \revb{1.1} & \revb{5.9}\\
\revb{20} & \revb{$30\times300$} & \revb{0.874} & \revb{0.215} & \revb{0.215} & \revb{1.4} & \revb{5.5}\\
\revb{21} & \revb{$20\times500$} & \revb{70.932} & \revb{1.148} & \revb{1.146} & \revb{1.2} & \revb{6.5}\\
\revb{22} & \revb{$20\times500$} & \revb{67.710} & \revb{4.252} & \revb{4.252} & \revb{1.3} & \revb{6.0}\\
\revb{23} & \revb{$20\times500$} & \revb{137.983} & \revb{2.328} & \revb{2.328} & \revb{1.5} & \revb{6.2}\\
\revb{24} & \revb{$20\times500$} & \revb{320.746} & \revb{34.511} & \revb{34.511} & \revb{1.2} & \revb{5.9}\\
\revb{25} & \revb{$50\times1000$} & \revb{16.217} & \revb{40.425} & \revb{0.0002} & \revb{5.0} & \revb{23.7}\\
\revb{26} & \revb{$50\times1000$} & \revb{26.760} & \revb{3.644} & \revb{1.102} & \revb{6.3} & \revb{25.1}\\
\revb{27} & \revb{$50\times1000$} & \revb{10.411} & \revb{1.087} & \revb{1.087} & \revb{4.9} & \revb{24.7}\\
\revb{28} & \revb{$50\times1000$} & \revb{1.016} & \revb{1.016} & \revb{0.501} & \revb{3.9} & \revb{22.1}\\
\revb{29} & \revb{$100\times2000$} & \revb{0.069} & \revb{2.540} & \revb{0.033} & \revb{21.5} & \revb{95.3}\\
\revb{30} & \revb{$100\times2000$} & \revb{0.178} & \revb{0.0045} & \revb{0.0045} & \revb{20.2} & \revb{99.1}\\
\revb{31} & \revb{$100\times2000$} & \revb{108.744} & \revb{34.591} & \revb{12.032} & \revb{22.3} & \revb{107.2}\\\bottomrule
\end{longtable}
\endgroup
\begin{revisedb}
The median lower-bound margins are $7.04$ (RF), $0.53$ (VNS-HK) and $0.32$ (TS-HK); the median reductions relative to RF are $86\%$ and $90\%$. With a $5\%$ relative tie threshold, the one-sided sign tests give $31$ wins, $0$ losses and $0$ ties for TS-HK against RF ($p=4.66\times10^{-10}$), $24$ wins, $4$ losses and $3$ ties for VNS-HK against RF ($p=9.00\times10^{-5}$), and $12$ wins, $0$ losses and $19$ ties for TS-HK against VNS-HK ($p=2.44\times10^{-4}$). All three $p$-values are below $0.01$. In problems 16, 19, 25, 29 the lower bound of VNS-HK exceeds that of RF by more than $5\%$. These statements concern \emph{sampled challenger lower bounds}; without upper bounds on $\phi$ they do not establish an ordering of the true worst-case margins. The runs required up to $107$ s for TS-HK and $22$ s for VNS-HK (size $100\times2000$); the median ratio of the VNS-HK time to the TS-HK time is $0.20$.

\paragraph{Effect of the shaking fallback}
The fallback stage of the shaking rule matters for VNS-HK. At a fully determined vertex the null-space direction vanishes, the shaken point coincides with the current point, and a search that relies on the null-space rule alone stalls at $x_R$. With the two-stage rule VNS-HK leaves such vertices; it improves on RF in 24 of the 31 problems and ties with TS-HK in 19. The price is that an accepted-move heuristic under a non-transitive comparison can also end at a point with a \emph{larger} margin than that of RF, which happens in 4 problems. TS-HK, which returns the sample-minimax visited point, shows no such loss in these experiments.
\end{revisedb}

\section{Conclusion}\label{sec:conclusion}
\begin{revised}
We derived a direct comparison formula for triangular hesitant fuzzy numbers, using modified Kerre's method componentwise under a specified fixed-characteristic matching convention. The comparison is computable in $O(p)$ arithmetic operations, but is generally non-transitive and does not coincide with an ordinary numeric order on degenerate crisp singletons. For positive-width objectives, a Kerre-optimal point must minimize a linear ranking functional; uniqueness conclusions and simplified vertex certificates require the stated nondegeneracy assumptions. A two-variable example from \citet{ghanbari2019} was shown rigorously to have no Kerre optimum by examining both the ranking minimizer and the only zero-width candidate.\\
The adapted VNS and tabu search procedures offer LP-oracle-based heuristics, but their convex-maximization subproblem is not globally solved merely by successive linearization. \revb{On 13 random problems with up to 5000 variables TS-HK returned the unique ranking minimizer. For all 51 sampled problems whose ranking minimizer is defeated, the degeneracy check confirmed that no Kerre-optimal solution exists. On the 20 small problems, where margins are exact, TS-HK reduced the median worst-case defeat margin by $90\%$ and VNS-HK by $15\%$; on the 31 larger problems, where only lower bounds are available, TS-HK was strictly better than VNS-HK on 12 problems and never worse, and VNS-HK ended with a larger lower bound than RF on 4 problems. Claims about true global defeat margins on large instances still require upper bounds on $\phi$.} Future work includes direct minimization of the true worst-case defeat margin, extensions beyond triangular HFNs, and hesitant constraint data.
\end{revised}

\section*{Acknowledgements}
The authors gratefully acknowledge the support of Kharazmi University. The first author thanks the Faculty of Mathematical Sciences, and the second author thanks the Mosaheb Institute of Mathematics for their support of this research.

\section*{Statements and Declarations}
\subsection*{Competing interests}
The authors declare that they have no known competing financial interests or personal relationships that could have appeared to influence the work reported in this paper.
\subsection*{Author contributions}
Mohammad Hasan Safareh contributed to the development of the algorithms, the implementation of the numerical experiments, and the preparation of the initial manuscript. Khatere Ghorbani-Moghadam contributed to the conceptualization of the study, the mathematical methodology, the interpretation of the results, supervision, and the critical revision of the manuscript. Both authors contributed to the discussion of the results and the preparation of the final manuscript.
\subsection*{Data availability}
\begin{revisedb}
The Python code, the stored test problems (constraint data, normalized cost components and starting points), the random seeds and the unrounded results of all tables are available from the authors.
\end{revisedb}

\appendix
\section{Validation checks for the numerical data}\label{app:checks}
\begin{revised}
\begin{proposition}[A finite degeneracy check under strictly positive spreads]\label{prop:degenerate-check}
Suppose $(c_j^{R,s}-c_j^{L,s})>0$ for every $j,s$, $X\subseteq\R_+^n$, and the linear ranking program has a unique minimizer $x_R$. If $0\notin X$, every feasible point has positive-width components. If $0\in X$, the only feasible point whose any component width is zero is $x=0$. In either case, after finding a feasible challenger that defeats $x_R$, it suffices additionally to check that $0$ is defeated (when feasible) to conclude that the problem has no Kerre-optimal solution.
\end{proposition}
\begin{proof}
For every component $s$, its width at $x$ is $(c^{R,s}-c^{L,s})^Tx$, a sum of positive coefficients times nonnegative variables. The width vanishes if and only if $x=0$. Every nonzero Kerre-optimal solution must equal $x_R$ by Theorem~\ref{thm:necessary}. If $x_R$ is defeated and, where relevant, $0$ is also defeated, no candidate remains.
\end{proof}
For the generated instances we record the characteristic normalization, check that all spreads are positive, verify uniqueness of $x_R$ and exhibit a challenger at $x_R$. Since $0\in X$ in these instances, we also give an explicit feasible $y$ with $\D(0,y)>0$. This is a finite and inexpensive check for the random families described in Section~\ref{sec:experiments}\revb{, and its outcome for every problem is reported there}.\\
The exact value of $\phi(x)$ is obtained by maximizing $\D(x,\cdot)$ over $\mathcal R_-(x)$, which is a concave problem, and over $\mathcal R_+(x)$ by complete vertex enumeration. For the larger instances only a challenger lower bound is available. The sign tests use the unrounded pairwise data, with the tie thresholds and the one-sided alternative stated in Section~\ref{sec:experiments}.
\end{revised}


\begin{thebibliography}{99}
\bibitem[Alsaad et al.(2024)Alsaad, Foroughi, Ghorbani-Moghadam, and Ghanbari]{alsaad2024fractional} Alsaad, D. K. I., Foroughi, A., Ghorbani-Moghadam, K., \& Ghanbari, R. (2024). Solving fuzzy fractional programming problems by VNS algorithm using modified Kerre's inequality. \emph{Edelweiss Applied Science and Technology, 8}(6), 7802--7812. \url{https://doi.org/10.55214/25768484.v8i6.3708}.
\bibitem[Bihari et al.(2025)Bihari, Jeevaraj, and Pamucar]{ranking2025} Bihari, R., Jeevaraj, S., \& Pamucar, D. (2025). A complete ranking principle for trapezoidal hesitant fuzzy sets and its application in solving trapezoidal hesitant fuzzy linear programming problems. \emph{Complex \& Intelligent Systems, 11}, Article 486. \url{https://doi.org/10.1007/s40747-025-02113-2}.
\bibitem[Dubois and Prade(1980)Dubois and Prade]{dubois} Dubois, D., \& Prade, H. (1980). \emph{Fuzzy Sets and Systems: Theory and Applications}. Academic Press. 
\bibitem[Frank and Wolfe(1956)Frank and Wolfe]{frank} Frank, M., \& Wolfe, P. (1956). An algorithm for quadratic programming. \emph{Naval Research Logistics Quarterly, 3}, 95--110. \url{https://doi.org/10.1002/nav.3800030109}.
\bibitem[Ganesan and Veeramani(2006)Ganesan and Veeramani]{ganesan} Ganesan, K., \& Veeramani, P. (2006). Fuzzy linear programs with trapezoidal fuzzy numbers. \emph{Annals of Operations Research, 143}, 305--315. \url{https://doi.org/10.1007/s10479-006-7390-1}.
\bibitem[Ghanbari et al.(2018)Ghanbari, Ghorbani-Moghadam, and Mahdavi-Amiri]{ghanbaribipolar} Ghanbari, R., Ghorbani-Moghadam, K., \& Mahdavi-Amiri, N. (2018). A direct method to compare bipolar LR fuzzy numbers. \emph{Advances in Fuzzy Systems, 2018}, 9578270. \url{https://doi.org/10.1155/2018/9578270}.
\bibitem[Ghanbari et al.(2019a)Ghanbari, Ghorbani-Moghadam, and Mahdavi-Amiri]{ghanbari2019} Ghanbari, R., Ghorbani-Moghadam, K., \& Mahdavi-Amiri, N. (2019a). A variable neighborhood search algorithm for solving fuzzy number linear programming problems using modified Kerre's method. \emph{IEEE Transactions on Fuzzy Systems, 27}(6), 1286--1294. \url{https://doi.org/10.1109/TFUZZ.2018.2876690}.
\bibitem[Ghanbari et al.(2019b)Ghanbari, Ghorbani-Moghadam, and Mahdavi-Amiri]{ghanbariquad} Ghanbari, R., Ghorbani-Moghadam, K., \& Mahdavi-Amiri, N. (2019b). A variables neighborhood search algorithm for solving fuzzy quadratic programming problems using modified Kerre's method. \emph{Soft Computing, 23}, 12305--12315. \url{https://doi.org/10.1007/s00500-019-03771-4}.
\bibitem[Ghanbari et al.(2020)Ghanbari, Ghorbani-Moghadam, Mahdavi-Amiri, and De Baets]{ghorbanireview2020} Ghanbari, R., Ghorbani-Moghadam, K., Mahdavi-Amiri, N., \& De Baets, B. (2020). Fuzzy linear programming problems: Models and solutions. \emph{Soft Computing, 24}(13), 10043--10073. \url{https://doi.org/10.1007/s00500-019-04519-w}.
\bibitem[Ghanbari et al.(2021)Ghanbari, Ghorbani-Moghadam, and Mahdavi-Amiri]{ghanbaripso} Ghanbari, R., Ghorbani-Moghadam, K., \& Mahdavi-Amiri, N. (2021). A time variant multi-objective particle swarm optimization algorithm for solving fuzzy number linear programming problems using modified Kerre's method. \emph{OPSEARCH, 58}, 403--424. \url{https://doi.org/10.1007/s12597-020-00482-5}.
\bibitem[Glover(1989)Glover]{glover} Glover, F. (1989). Tabu search---Part I. \emph{ORSA Journal on Computing, 1}(3), 190--206. \url{https://doi.org/10.1287/ijoc.1.3.190}.
\bibitem[Hansen and Mladenovi\'c(2001)Hansen and Mladenovi\'c]{hansen} Hansen, P., \& Mladenovi\'c, N. (2001). Variable neighborhood search: Principles and applications. \emph{European Journal of Operational Research, 130}, 449--467. \url{https://doi.org/10.1016/S0377-2217(00)00100-4}.
\bibitem[Ibrahim-Alsaad et al.(2025)Ibrahim-Alsaad, Foroughi, Ghorbani-Moghadam, and Ghanbari]{alsaad2025bipolarfractional} Ibrahim-Alsaad, D. K., Foroughi, A., Ghorbani-Moghadam, K., \& Ghanbari, R. (2025). Optimizing bipolar fuzzy fractional programming problems using the variable neighborhood search algorithm. \emph{Fuzzy Optimization and Modeling Journal, 6}(1), article 062501. \url{https://doi.org/10.57647/j.fomj.2025.16559}.
\bibitem[Mahdavi-Amiri and Nasseri(2006)Mahdavi-Amiri and Nasseri]{mahdavi2006} Mahdavi-Amiri, N., \& Nasseri, S. H. (2006). Duality in fuzzy number linear programming by use of a certain linear ranking function. \emph{Applied Mathematics and Computation, 180}, 206--216. \url{https://doi.org/10.1016/j.amc.2005.11.161}.
\bibitem[Maleki et al.(2000)Maleki, Tata, and Mashinchi]{maleki} Maleki, H. R., Tata, M., \& Mashinchi, M. (2000). Linear programming with fuzzy variables. \emph{Fuzzy Sets and Systems, 109}, 21--33. \url{https://doi.org/10.1016/S0165-0114(98)00066-9}.
\bibitem[Mehrabian et al.(2026)Mehrabian, Ghanbari, and Ghorbani-Moghadam]{mehrabian2026absga} Mehrabian, A., Ghanbari, R., \& Ghorbani-Moghadam, K. (2026). An ABS--GA algorithm for solving fuzzy optimization problems. \emph{Fuzzy Optimization and Modeling Journal, 7}(1). \url{https://doi.org/10.57647/fomj.2026.0701.04}.
\bibitem[Rahdar et al.(2025)Rahdar, Ghanbari, Ghorbani-Moghadam, Sadeghi, and Heidari]{rahdar2025terminal} Rahdar, S., Ghanbari, R., Ghorbani-Moghadam, K., Sadeghi, S., \& Heidari, D. (2025). A new model for facility bus terminal location problem based on modified Kerre's inequality. \emph{Soft Computing, 29}(6), 2819--2828. \url{https://doi.org/10.1007/s00500-025-10584-1}.
\bibitem[Ranjbar et al.(2020)Ranjbar, Miri, and Effati]{ranjbar2020} Ranjbar, M., Miri, S. M., \& Effati, S. (2020). Hesitant fuzzy numbers with $(\alpha,k)$-cuts in compact intervals and applications. \emph{Expert Systems with Applications, 151}, 113363. \url{https://doi.org/10.1016/j.eswa.2020.113363}.
\bibitem[Ranjbar et al.(2022)Ranjbar, Miri, and Effati]{ranjbar2022} Ranjbar, M., Miri, S. M., \& Effati, S. (2022). Arithmetic operations and ranking of hesitant fuzzy numbers by extension principle. \emph{Iranian Journal of Fuzzy Systems, 19}(1), 97--114. 
\bibitem[Saghi et al.(2023)Saghi, Nazemi, Effati, and Ranjbar]{saghi2023} Saghi, S., Nazemi, A., Effati, S., \& Ranjbar, M. (2023). Simplex algorithm for hesitant fuzzy linear programming problem with hesitant cost coefficient. \emph{Iranian Journal of Fuzzy Systems, 20}(1), 137--152. \url{https://doi.org/10.22111/ijfs.2023.7351}.
\bibitem[Sohrabi et al.(2024)Sohrabi, Ghanbari, Ghorbani-Moghadam, and Sadeghi]{sohrabi2024portfolio} Sohrabi, A. A., Ghanbari, R., Ghorbani-Moghadam, K., \& Sadeghi, S. (2024). A new fuzzy model for multi-criteria project portfolio selection based on modified Kerre's inequality. \emph{OPSEARCH, 61}(1), 33--50. \url{https://doi.org/10.1007/s12597-023-00685-6}.
\bibitem[Torra(2010)Torra]{torra} Torra, V. (2010). Hesitant fuzzy sets. \emph{International Journal of Intelligent Systems, 25}, 529--539. \url{https://doi.org/10.1002/int.20418}.
\bibitem[Wang and Kerre(2001a)Wang and Kerre]{wang1} Wang, X., \& Kerre, E. E. (2001a). Reasonable properties for the ordering of fuzzy quantities (I). \emph{Fuzzy Sets and Systems, 118}, 375--385. \url{https://doi.org/10.1016/S0165-0114(99)00062-7}.
\bibitem[Wang and Kerre(2001b)Wang and Kerre]{wang2} Wang, X., \& Kerre, E. E. (2001b). Reasonable properties for the ordering of fuzzy quantities (II). \emph{Fuzzy Sets and Systems, 118}, 387--405. \url{https://doi.org/10.1016/S0165-0114(99)00063-9}.
\bibitem[Xu et al.(2026)Xu, Sun, and Xiao]{xu2026} Xu, Y., Sun, C., \& Xiao, Y. (2026). A survey on hesitant fuzzy linear programming: Models and methods. \emph{Operations Research Perspectives, 16}, 100387. \url{https://doi.org/10.1016/j.orp.2026.100387}.
\end{thebibliography}
\end{document}